\documentclass[letterpaper,10pt,conference]{IEEEtran}

\IEEEoverridecommandlockouts

\usepackage{amsmath,amssymb,amsfonts,amsthm}
\usepackage{mathtools}
\usepackage{cite}
\usepackage{flushend}

\theoremstyle{plain}
\newtheorem{theorem}{Theorem}
\newtheorem{lemma}[theorem]{Lemma}
\newtheorem{proposition}[theorem]{Proposition}

\theoremstyle{definition}
\newtheorem{assumption}{Assumption}
\newtheorem{example}{Example}
\theoremstyle{remark}
\newtheorem{remark}{Remark}

\newcommand{\RR}{\mathbb{R}}
\newcommand{\NN}{\mathbb{N}}
\newcommand{\PP}{\mathbb{P}}
\newcommand{\EE}{\mathbb{E}}
\newcommand{\one}{\mathbf{1}}
\newcommand{\DeltaX}{\Delta}
\newcommand{\calB}{\mathcal{B}}
\newcommand{\calA}{\mathcal{A}}
\newcommand{\calY}{\mathcal{Y}}
\newcommand{\calX}{\mathcal{X}}
\newcommand{\calP}{\mathcal{P}}
\newcommand{\dirac}{\delta}
\DeclareMathOperator*{\argmin}{arg\,min}
\DeclareMathOperator*{\argmax}{arg\,max}
\DeclareMathOperator{\spanop}{span}
\DeclareMathOperator{\supp}{supp}
\DeclareMathOperator{\osc}{osc}
\newcommand{\Aproj}{\mathfrak A}

\begin{document}

\title{Coupled Projective Accessibility for Average-Cost POMDPs}

\author{Shun-Pin~Hsu,~\IEEEmembership{Member,~IEEE}%
\thanks{S.-P. Hsu is with the Department of Electrical Engineering, National Chi-Nan University, Puli, Nantou, Taiwan.}}

\maketitle

\begin{abstract}
This paper develops a law-level relaxation of an earlier relative-accessibility condition for finite-state partially observed Markov decision processes under the long-run average-cost criterion. Rather than comparing extremal discounted-optimal filters along a common observation history and the same reference action tree, the proposed condition couples their finite-step posterior laws and permits a different comparison tree. A directed cone-order overlap and concavity yield an explicit uniform span bound, a bounded solution of the average-cost optimality equation, and a stationary average-cost optimal policy. Relative accessibility implies the new condition, while a controlled two-state example shows that the converse fails.
\end{abstract}

\section{Introduction}

A finite-state partially observed Markov decision process (POMDP) can be transformed into a completely observed Markov decision process on the probability simplex by using the conditional state distribution as the state \cite{BertsekasShreve1978}. For discounted costs, the Bellman operator is contractive. Under the long-run average-cost criterion, however, existence of a bounded solution to the average-cost optimality equation (ACOE) generally requires additional recurrence, accessibility, or filter-stability assumptions \cite{ArapostathisBorkarFernandezGhoshMarcus1993,Ross1968,Platzman1980,Borkar2000AveragePOMDP,Borkar2007Correction}.

A standard vanishing-discount route is to prove a uniform bound on the span of the discounted value functions as the discount factor approaches one. Coupling-based dynamic programming under partial observation has also been developed in \cite{Borkar2003ErgodicPOMDP,BorkarBudhiraja2004POMDP}. More recently, global nonlinear-filter contraction has been used to obtain average-cost optimality and approximation results for compact-state POMDPs \cite{DemirciKaraYuksel2024AverageCost}. The present work instead stays in the finite-state setting and targets only the span estimate required by the vanishing-discount argument.

The closest published result is the finite-state analysis in \cite{HsuChuangArapostathis2006SCL}. It compares discounted-optimal filters initialized at beliefs minimizing and maximizing the discounted value function. Its relative-accessibility condition is synchronous: the two posteriors are compared along the same observation history under the same reference action tree. This restriction can fail when the reference tree assigns no common positive-probability history to the two extremal beliefs, even though another admissible comparison action drives the maximizing belief to the same terminal posterior law as the minimizing belief.

This paper introduces a direct law-level relaxation, called \emph{coupled projective accessibility}. Within a uniformly bounded horizon, the two terminal posterior laws need only admit a coupling with uniformly positive expected cone-order overlap. The coupling may pair different observation histories, and the maximizing belief may use a different finite-horizon comparison tree. A concavity inequality converts this overlap into an explicit discounted-span estimate; the vanishing-discount result in \cite{HsuChuangArapostathis2006SCL} then yields a bounded solution of the ACOE and a stationary average-cost optimal policy. We also prove quantitatively that the relative-accessibility condition in \cite{HsuChuangArapostathis2006SCL} implies the proposed condition with a positive projective-overlap constant.

We note that the projective terminology is motivated by the classical lower cone ratio and positive-operator contraction theory \cite{Birkhoff1957,Bushell1973,LeGlandOudjane2004}, and the contributions of the paper are deliberately focused: a new sufficient condition, its span theorem, its relation to the condition in \cite{HsuChuangArapostathis2006SCL}, and an example that makes the relaxation directly visible.

\section{Model and Posterior Laws}\label{sec:model}

Let \(\calX=\{1,\ldots,n\}\) be the hidden state space, let \(\calY\) be finite, and let \(\calA\) be compact. For \(y\in\calY\) and \(a\in\calA\), define
\begin{equation}
 Q_{ij}(y,a):=\PP(X_{t+1}=j,Y_{t+1}=y\mid X_t=i,A_t=a),
 \label{eq:Q}
\end{equation}
where \(a\mapsto Q(y,a)\) is continuous and \(\sum_{y,j}Q_{ij}(y,a)=1\). The bounded stage cost \(c(i,a)\) is continuous in \(a\), and
\begin{equation}
 \osc(c):=\max_{i,a}c(i,a)-\min_{i,a}c(i,a).
 \label{eq:osc}
\end{equation}
The belief space is
\begin{equation}
 \DeltaX:=\{\psi\in\RR_+^{1\times n}:\psi\one=1\}.
\end{equation}
Let \(e_i\) denote the \(i\)th vertex of \(\DeltaX\), and set \(\bar\psi:=n^{-1}\one^{\mathsf T}\). For \(\psi\in\DeltaX\), define
\begin{align}
 p_a(\psi,y)&:=\psi Q(y,a)\one,\notag\\
 F_a(\psi,y)&:=\frac{\psi Q(y,a)}{p_a(\psi,y)}
 \quad\text{if }p_a(\psi,y)>0,
 \label{eq:filter}
\end{align}
with an arbitrary value assigned when \(p_a(\psi,y)=0\). The belief-stage cost is \(\widetilde c(\psi,a):=\sum_i\psi_i c(i,a)\). For an admissible policy \(\pi\), let \(\{\Psi_t\}\) and \(\{A_t\}\) denote the induced belief and action processes. Its average cost is
\begin{equation}
 J(\psi,\pi):=\limsup_{N\to\infty}\frac1N
 \EE_\psi^\pi\!\left[\sum_{t=0}^{N-1}\widetilde c(\Psi_t,A_t)\right].
 \label{eq:average-cost}
\end{equation}
For a bounded function \(h\) on \(\DeltaX\), write
\begin{equation}
 \spanop(h):=\sup_{\psi\in\DeltaX}h(\psi)-\inf_{\psi\in\DeltaX}h(\psi).
 \label{eq:span}
\end{equation}
This quantity is unchanged when a constant is added to \(h\), which is why it is the natural seminorm for relative values.

For \(\beta\in(0,1)\), the discounted value function is the unique bounded continuous solution of
\begin{equation}
 v_\beta(\psi)=\min_{a\in\calA}\left\{\widetilde c(\psi,a)
 +\beta\sum_{y\in\calY}p_a(\psi,y)
 v_\beta(F_a(\psi,y))\right\}.
 \label{eq:DCOE}
\end{equation}
For finite-state POMDPs, \(v_\beta\) is concave on \(\DeltaX\), and a stationary discounted-optimal selector exists \cite{BertsekasShreve1978,HsuChuangArapostathis2006SCL}. The ACOE is
\begin{equation}
 g+h(\psi)=\min_{a\in\calA}\left\{\widetilde c(\psi,a)
 +\sum_{y\in\calY}p_a(\psi,y)h(F_a(\psi,y))\right\}.
 \label{eq:ACOE}
\end{equation}
We use the following result from \cite[Th.~7]{HsuChuangArapostathis2006SCL}.

\begin{lemma}[Vanishing-discount criterion]\label{lem:vanishing}
If, for some \(\beta_0<1\),
\begin{equation}
 \sup_{\beta\in[\beta_0,1)}\spanop(v_\beta)<\infty,
 \label{eq:span-criterion}
\end{equation}
then \eqref{eq:ACOE} admits a bounded concave solution. Every measurable selector attaining the minimum is stationary average-cost optimal.
\end{lemma}

Adding a constant to all stage costs shifts \(v_\beta\) by a belief-independent amount and therefore does not change its span or any minimizing selector. Moreover, for \(\beta\le\beta_0\), boundedness of the stage cost gives
\begin{equation}
 \spanop(v_\beta)\le\frac{\osc(c)}{1-\beta_0}.
\end{equation}
Hence only discount factors approaching one require a separate span estimate.

For each \(\beta\), choose
\begin{equation}
 \psi_\beta^-\in\argmin_\psi v_\beta(\psi),\qquad
 \psi_\beta^+\in\argmax_\psi v_\beta(\psi),
 \label{eq:extrema}
\end{equation}
and a stationary discounted-optimal selector \(f_\beta\). When the extrema or selector are nonunique, all subsequent existence statements are understood with respect to one consistent family of such choices.

A depth-\(k\) action tree \(\mathbf a=\{a_t:0\le t<k\}\) consists of maps \(a_t:\calY^t\to\calA\); thus it assigns one action to every observation history \(y^t=(y_1,\ldots,y_t)\), with \(y^0\) the empty history. If \(|\calY|=m\), it contains \(1+m+\cdots+m^{k-1}\) action entries and has \(m^k\) leaves. For \(r=y^k\), define
\begin{align}
 M_{\mathbf a}(r)&:=Q(y_1,a_0)Q(y_2,a_1(y^1))\cdots Q(y_k,a_{k-1}(y^{k-1})),\label{eq:path-product}\\
 p_{\mathbf a}(\psi,r)&:=\psi M_{\mathbf a}(r)\one,\notag\\
 F_{\mathbf a}(\psi,r)&:=
 \begin{cases}
 \displaystyle\frac{\psi M_{\mathbf a}(r)}{p_{\mathbf a}(\psi,r)},&p_{\mathbf a}(\psi,r)>0,\\[1ex]
 \bar\psi,&p_{\mathbf a}(\psi,r)=0.
 \end{cases}
 \label{eq:path-posterior}
\end{align}
The arbitrary value in the zero-probability case does not affect the corresponding posterior law.

Let \(\mathbf a_\beta^-\) denote the tree generated recursively by \(f_\beta\) from \(\psi_\beta^-\): set \(\psi_0=\psi_\beta^-\), and for each history \(y^t\), let
\begin{align}
 a_{\beta,t}^-(y^t)&:=f_\beta(\psi_t(y^t)),\notag\\
 \psi_{t+1}(y^{t+1})&:=F_{a_{\beta,t}^-(y^t)}\bigl(\psi_t(y^t),y_{t+1}\bigr).
 \label{eq:reference-tree}
\end{align}
On a history having zero probability from \(\psi_\beta^-\), fix an arbitrary continuation action as part of the tree. For \(x\in\DeltaX\), let \(\delta_x\) denote the Dirac probability measure concentrated at \(x\). For any depth-\(k\) comparison tree \(\mathbf a\) from \(\psi_\beta^+\), define the terminal posterior laws
\begin{align}
 \mu_{\beta,k}^{-}
 &:=\sum_{r\in\calY^k}p_{\mathbf a_\beta^-}(\psi_\beta^-,r)
 \dirac_{F_{\mathbf a_\beta^-}(\psi_\beta^-,r)},\notag\\
 \mu_{\beta,k}^{+,\mathbf a}
 &:=\sum_{s\in\calY^k}p_{\mathbf a}(\psi_\beta^+,s)
 \dirac_{F_{\mathbf a}(\psi_\beta^+,s)}.
 \label{eq:terminal-laws}
\end{align}
The first tree is optimal from \(\psi_\beta^-\). The second is only required to be admissible and may differ from the first. Each object in \eqref{eq:terminal-laws} is a probability measure on the belief simplex, that is, an element of \(\calP(\DeltaX)\) and a map \(\calB(\DeltaX)\to[0,1]\). For example, for every Borel set \(B\subseteq\DeltaX\),
\[
 \mu_{\beta,k}^-(B)=\sum_{r\in\calY^k}p_{\mathbf a_\beta^-}(\psi_\beta^-,r)
 \mathbf 1_B\!\left(F_{\mathbf a_\beta^-}(\psi_\beta^-,r)\right).
\]
Thus \(\mu_{\beta,k}^-\) is the distribution of the random posterior belief after \(k\) observations. Its support has at most \(|\calY|^k\) atoms, fewer when different histories yield the same posterior. The superscript ``\(-\)'' only records that the law starts from the minimizing belief. The same interpretation applies to \(\mu_{\beta,k}^{+,\mathbf a}\). This asymmetry is exactly what the span proof needs: the optimal tree gives an equality at the minimizing belief, while any admissible comparison tree gives an upper bound at the maximizing belief.

\section{Coupled Projective Accessibility}\label{sec:condition}

Write a belief as \(\xi=(\xi_1,\ldots,\xi_n)\); here the subscript \(j\) denotes a hidden-state coordinate. For \(\xi,\zeta\in\DeltaX\), define the directed cone-order overlap
\begin{equation}
 \alpha(\xi,\zeta):=\sup\{a\in[0,1]:\xi\ge a\zeta\}
 =\min_{j:\zeta_j>0}\frac{\xi_j}{\zeta_j}.
 \label{eq:alpha}
\end{equation}
This is the lower cone ratio associated with projective metrics \cite{Birkhoff1957,Bushell1973}. Letting \(\supp(x):=\{j:x_j>0\}\), it is suggested by~(\ref{eq:alpha}) that \(\alpha(\xi,\zeta)=0\) if \(\supp(\zeta)\nsubseteq\supp(\xi)\).

For probability measures \(\mu,\nu\) on \(\DeltaX\), let \(\Gamma(\mu,\nu)\) be the set of joint probability measures on \(\DeltaX\times\DeltaX\) having marginals \(\mu\) and \(\nu\). Define
\begin{equation}
 \Aproj(\mu,\nu):=\sup_{\Lambda\in\Gamma(\mu,\nu)}
 \int\alpha(\xi,\zeta)\,\Lambda(d\xi,d\zeta).
 \label{eq:Aproj}
\end{equation}
Thus \(\Aproj\) chooses the pairing of posterior outcomes that maximizes their expected directed overlap. A coupling is an analytical joint distribution; it need not coincide with the physical joint realization of two filters.

\begin{lemma}[Concavity and projective overlap]\label{lem:concavity}
Let \(h:\DeltaX\to\RR\) be bounded and concave. Then
\begin{equation}
 h(\zeta)-h(\xi)
 \le\bigl(1-\alpha(\xi,\zeta)\bigr)\spanop(h).
 \label{eq:pointwise-bound}
\end{equation}
Consequently,
\begin{equation}
 \int h\,d\nu-\int h\,d\mu
 \le\bigl(1-\Aproj(\mu,\nu)\bigr)\spanop(h).
 \label{eq:law-bound}
\end{equation}
\end{lemma}

\begin{IEEEproof}
Let \(S:=\spanop(h)\). If \(S=0\), then \(h\) is constant and both conclusions are immediate. Assume \(S>0\) and define
\[
 \bar h(x):=\frac{h(x)-\inf_{z\in\DeltaX}h(z)}{S}.
\]
Then \(\bar h\) is concave, \(0\le\bar h\le1\), and
\(h(\zeta)-h(\xi)=S[\bar h(\zeta)-\bar h(\xi)]\). Set \(a:=\alpha(\xi,\zeta)\). If \(a=1\), then \(\xi\ge\zeta\) componentwise; since both vectors have unit mass, \(\xi=\zeta\), and \eqref{eq:pointwise-bound} holds with equality.

Suppose \(a<1\). By the definition of \(a\), \(\xi-a\zeta\ge0\). Moreover,
\[
 (\xi-a\zeta)\one=1-a.
\]
Hence
\[
 r:=\frac{\xi-a\zeta}{1-a}\in\DeltaX,\qquad
 \xi=a\zeta+(1-a)r.
\]
Concavity and nonnegativity of \(\bar h\) give
\begin{align*}
 \bar h(\xi)
 &\ge a\bar h(\zeta)+(1-a)\bar h(r)\\
 &\ge a\bar h(\zeta).
\end{align*}
Therefore
\[
 \bar h(\zeta)-\bar h(\xi)
 \le(1-a)\bar h(\zeta)\le1-a.
\]
Multiplication by \(S\) proves \eqref{eq:pointwise-bound}.

For \eqref{eq:law-bound}, fix any \(\Lambda\in\Gamma(\mu,\nu)\). The marginal identities imply
\begin{align*}
 \int h\,d\nu-\int h\,d\mu
 &=\int_{\DeltaX\times\DeltaX}[h(\zeta)-h(\xi)]
 \;\Lambda(d\xi,d\zeta)\\
 &\le S\left[1-\int_{\DeltaX\times\DeltaX}
 \alpha(\xi,\zeta)\,\Lambda(d\xi,d\zeta)\right].
\end{align*}
The inequality holds for every coupling. Taking a supremum of the expected overlap over \(\Gamma(\mu,\nu)\) yields \eqref{eq:law-bound}; an approximating sequence covers the case in which the supremum is not attained.
\end{IEEEproof}

\begin{assumption}[Coupled projective accessibility]\label{ass:CPA}
There exist \(\gamma>0\), \(k_0\in\NN\), and \(\beta_0<1\) such that, for every \(\beta\in[\beta_0,1)\), there are \(k\le k_0\) and a depth-\(k\) comparison tree \(\mathbf a\) satisfying
\begin{equation}
 \Aproj(\mu_{\beta,k}^-,\mu_{\beta,k}^{+,\mathbf a})\ge\gamma.
 \label{eq:CPA}
\end{equation}
\end{assumption}

\begin{theorem}[Span bound and ACOE]\label{thm:main}
Suppose \eqref{eq:CPA} holds for a particular \(\beta\), horizon \(k\), and comparison tree. Then
\begin{equation}
 \spanop(v_\beta)
 \le
 \frac{\osc(c)\sum_{t=0}^{k-1}\beta^t}
 {1-\beta^k(1-\gamma)}.
 \label{eq:finite-span}
\end{equation}
Under Assumption~\ref{ass:CPA},
\begin{equation}
 \sup_{\beta\in[\beta_0,1)}\spanop(v_\beta)
 \le\frac{k_0\osc(c)}{\gamma}.
 \label{eq:uniform-span}
\end{equation}
Consequently, the ACOE admits a bounded concave solution and a stationary average-cost optimal selector.
\end{theorem}

\begin{IEEEproof}
Set \(S_\beta=\spanop(v_\beta)=v_\beta(\psi_\beta^+)-v_\beta(\psi_\beta^-)\). Let \(C_{\beta,k}^-\) be the expected discounted cost over the first \(k\) stages under the discounted-optimal tree from \(\psi_\beta^-\), and let \(C_{\beta,k}^+(\mathbf a)\) be the corresponding cost under the comparison tree from \(\psi_\beta^+\). Iterating \eqref{eq:DCOE} gives
\begin{align}
 v_\beta(\psi_\beta^-)
 &=C_{\beta,k}^-+\beta^k\int v_\beta\,d\mu_{\beta,k}^-,\notag\\
 v_\beta(\psi_\beta^+)
 &\le C_{\beta,k}^+(\mathbf a)
 +\beta^k\int v_\beta\,d\mu_{\beta,k}^{+,\mathbf a}.
 \label{eq:kstep-comparison}
\end{align}
The first relation is an equality because the reference tree is discounted optimal; the second is an upper bound because the comparison tree is merely admissible. Since every expected one-stage cost lies between \(\min c\) and \(\max c\),
\begin{equation}
 C_{\beta,k}^+(\mathbf a)-C_{\beta,k}^-
 \le \osc(c)\sum_{t=0}^{k-1}\beta^t.
 \label{eq:cost-difference}
\end{equation}
Subtracting the two relations in \eqref{eq:kstep-comparison} and applying Lemma~\ref{lem:concavity} to the concave function \(v_\beta\) yields
\begin{align}
 S_\beta
 &\le \osc(c)\sum_{t=0}^{k-1}\beta^t
 +\beta^k\left(\int v_\beta\,d\mu_{\beta,k}^{+,\mathbf a}
 -\int v_\beta\,d\mu_{\beta,k}^-\right)\notag\\
 &\le \osc(c)\sum_{t=0}^{k-1}\beta^t
 +\beta^k(1-\gamma)S_\beta.
 \label{eq:span-recursion}
\end{align}
Rearrangement proves \eqref{eq:finite-span}. Under Assumption~\ref{ass:CPA}, \(k\le k_0\), \(\sum_{t=0}^{k-1}\beta^t\le k_0\), and \(1-\beta^k(1-\gamma)\ge\gamma\); hence \eqref{eq:uniform-span} follows. Lemma~\ref{lem:vanishing} completes the proof.
\end{IEEEproof}

\begin{remark}
Assumption~\ref{ass:CPA} concerns only the two extremal discounted-value laws. It requires no contraction for arbitrary beliefs or every action. Thus it is tailored to the vanishing-discount span estimate, not to global filter stability. It is directional because the order in \(\alpha(\xi,\zeta)\) matches the difference \(v_\beta(\zeta)-v_\beta(\xi)\) in the proof.
\end{remark}

\section{Comparison With Relative Accessibility}\label{sec:comparison}

To recover the synchronous construction of \cite{HsuChuangArapostathis2006SCL}, use the same reference tree \(\mathbf a_\beta^-\) from both extremal beliefs. Write
\begin{align}
 p_\beta^\pm(r)&:=p_{\mathbf a_\beta^-}(\psi_\beta^\pm,r),\notag\\
 F_\beta^\pm(r)&:=F_{\mathbf a_\beta^-}(\psi_\beta^\pm,r).
\end{align}
The relative-accessibility condition in \cite{HsuChuangArapostathis2006SCL} requires constants \(\eta>0\), \(k_0\), and \(\beta_0<1\) such that, for every \(\beta\ge\beta_0\), some \(k\le k_0\) and set \(E\subseteq\calY^k\) satisfy
\begin{equation}
 \sum_{r\in E}p_\beta^-(r)\ge\eta,
 \label{eq:old-prob}
\end{equation}
with, for every \(r\in E\),
\begin{equation}
 F_\beta^-(r)\ge\eta F_\beta^+(r),
 \qquad
 p_\beta^+(r)\ge\eta p_\beta^-(r).
 \label{eq:old-relative}
\end{equation}

\begin{proposition}\label{prop:old-implies-new}
If \eqref{eq:old-prob}--\eqref{eq:old-relative} hold uniformly with \(\eta>0\), then Assumption~\ref{ass:CPA} holds with \(\gamma=\eta^3\).
\end{proposition}

\begin{IEEEproof}
Match the same history \(r\in E\) over mass \(\min\{p_\beta^-(r),p_\beta^+(r)\}\). By \eqref{eq:old-relative}, the total matched mass is at least
\begin{equation}
 \sum_{r\in E}\eta p_\beta^-(r)\ge\eta^2.
\end{equation}
Every matched posterior pair has \(\alpha(F_\beta^-(r),F_\beta^+(r))\ge\eta\). Completing the residual marginals arbitrarily gives expected overlap at least \(\eta^2\eta=\eta^3\).
\end{IEEEproof}

The converse can fail because the new condition permits both nonsynchronous pairing of observation histories and a comparison tree different from the minimizing reference tree. The example below isolates the second mechanism: a different comparison action succeeds even though the minimizing reference tree fails.

\section{Numerical Example}\label{sec:examples}

The example below shows that the relative-accessibility certificate in \cite{HsuChuangArapostathis2006SCL} can fail while Assumption~\ref{ass:CPA} holds. This comparison concerns that sufficient certificate; the general vanishing-discount result in \cite[Th.~7]{HsuChuangArapostathis2006SCL} remains applicable whenever a uniform span bound is established by another method.

\begin{example}[Different comparison actions]\label{ex:reset}
Let \(\calX=\{1,2\}\), \(\calY=\{a,b\}\), and \(\calA=\{L,R\}\). Action \(L\) preserves and reveals the state, while \(R\) resets either state to state \(1\):
\begin{align}
 Q(a,L)&=\begin{bmatrix}1&0\\0&0\end{bmatrix},&
 Q(b,L)&=\begin{bmatrix}0&0\\0&1\end{bmatrix},\notag\\
 Q(a,R)&=\begin{bmatrix}1&0\\1&0\end{bmatrix},&
 Q(b,R)&=0.
 \label{eq:reset-Q}
\end{align}
Let
\begin{equation}
 c(\cdot,L)=(0,1)^{\mathsf T},\qquad
 c(\cdot,R)=(.2,1.2)^{\mathsf T}.
\end{equation}
At \(e_1\), action \(L\) maintains zero cost, so \(v_\beta(e_1)=0\). At \(e_2\), action \(L\) forever costs \((1-\beta)^{-1}\), whereas one application of \(R\) costs \(1.2\) and moves the belief to \(e_1\). Consequently, for \(\beta>1/6\),
\begin{equation}
 v_\beta(e_2)=1.2.
\end{equation}
For a general belief \((p,1-p)\), action \(L\) reveals the state and action \(R\) resets it, which gives
\begin{equation}
 v_\beta(p)=\min\{(1-p)(1+1.2\beta),\ 1.2-p\}.
 \label{eq:reset-value}
\end{equation}
Both affine terms decrease with \(p\); hence \(\psi_\beta^-=e_1\), \(\psi_\beta^+=e_2\), and \(\spanop(v_\beta)=1.2\). The switching threshold is
\begin{equation}
 p<1-\frac{.2}{1.2\beta}.
\end{equation}
At \(\beta=.9\), action \(R\) is optimal for \(p<.8148\), so the selector is genuinely belief dependent.

The minimizing reference tree uses \(L\) and produces \(\dirac_{e_1}\). Under the same reference tree, the only positive history from \(e_1\) is \(a^k\), while its probability from \(e_2\) is zero for every \(k\). Thus the relative-accessibility condition in \cite{HsuChuangArapostathis2006SCL} fails at every horizon. The comparison tree using \(R\) at the first stage, however, produces \(\dirac_{e_1}\) from \(e_2\). Therefore \(\Aproj=1\), and Theorem~\ref{thm:main} gives the exact bound \(\spanop(v_\beta)\le1.2\). For the average-cost problem,
\begin{equation}
 g=0,\qquad h(p)=\min\{2.2(1-p),\ 1.2-p\}
\end{equation}
is a normalized bias function.
\end{example}

\section{Conclusion}

Coupled projective accessibility relaxes the synchronous relative-accessibility mechanism in \cite{HsuChuangArapostathis2006SCL}. Instead of comparing posterior beliefs along the same observation history under the same reference action tree, it compares their finite-step laws through an optimized coupling and permits a different comparison tree. The resulting expected cone-order overlap yields a simple span recursion, a uniform bound on the discounted value spans, and therefore a bounded solution of the ACOE and a stationary average-cost optimal policy.

The controlled two-state example demonstrates that the relaxation is strict. Under the minimizing reference tree, the relative-accessibility condition in \cite{HsuChuangArapostathis2006SCL} fails at every finite horizon, whereas a different one-step comparison action makes the two terminal posterior laws identical and gives unit projective overlap. Future work will seek primitive graph- and matrix-product conditions that verify coupled projective accessibility without computing discounted extremizers or optimal selectors.

\bibliographystyle{IEEEtran}
\bibliography{refs}

@book{BertsekasShreve1978,
  author    = {Bertsekas, Dimitri P. and Shreve, Steven E.},
  title     = {Stochastic Optimal Control: The Discrete-Time Case},
  series    = {Mathematics in Science and Engineering},
  volume    = {139},
  publisher = {Academic Press},
  address   = {New York, NY, USA},
  year      = {1978}
}

@article{ArapostathisBorkarFernandezGhoshMarcus1993,
  author  = {Arapostathis, Ari and Borkar, Vivek S. and Fern{\'a}ndez-Gaucherand, Emmanuel and Ghosh, Mrinal K. and Marcus, Steven I.},
  title   = {Discrete-time controlled {M}arkov processes with average cost criterion: A survey},
  journal = {SIAM J. Control Optim.},
  volume  = {31},
  number  = {2},
  pages   = {282--344},
  year    = {1993},
  doi     = {10.1137/0331018}
}

@article{Ross1968,
  author  = {Ross, Sheldon M.},
  title   = {Arbitrary state {M}arkovian decision processes},
  journal = {Ann. Math. Statist.},
  volume  = {39},
  number  = {6},
  pages   = {2118--2122},
  year    = {1968}
}

@article{Platzman1980,
  author  = {Platzman, Loren K.},
  title   = {Optimal infinite-horizon undiscounted control of finite probabilistic systems},
  journal = {SIAM J. Control Optim.},
  volume  = {18},
  number  = {4},
  pages   = {362--380},
  year    = {1980},
  doi     = {10.1137/0318028}
}

@article{Borkar2000AveragePOMDP,
  author  = {Borkar, Vivek S.},
  title   = {Average cost dynamic programming equations for controlled {M}arkov chains with partial observations},
  journal = {SIAM J. Control Optim.},
  volume  = {39},
  number  = {3},
  pages   = {673--681},
  year    = {2000},
  doi     = {10.1137/S0363012998345172}
}

@article{Borkar2007Correction,
  author  = {Borkar, Vivek S.},
  title   = {Dynamic programming for ergodic control of {M}arkov chains under partial observations: A correction},
  journal = {SIAM J. Control Optim.},
  volume  = {45},
  number  = {6},
  pages   = {2299--2304},
  year    = {2007},
  doi     = {10.1137/05064610X}
}

@article{Borkar2003ErgodicPOMDP,
  author  = {Borkar, Vivek S.},
  title   = {Dynamic programming for ergodic control with partial observations},
  journal = {Stochastic Process. Appl.},
  volume  = {103},
  number  = {2},
  pages   = {293--310},
  year    = {2003},
  doi     = {10.1016/S0304-4149(02)00190-4}
}

@article{BorkarBudhiraja2004POMDP,
  author  = {Borkar, Vivek S. and Budhiraja, Amarjit},
  title   = {A further remark on dynamic programming for partially observed {M}arkov processes},
  journal = {Stochastic Process. Appl.},
  volume  = {112},
  number  = {1},
  pages   = {79--93},
  year    = {2004},
  doi     = {10.1016/j.spa.2004.01.011}
}

@article{HsuChuangArapostathis2006SCL,
  author  = {Hsu, Shun-Pin and Chuang, Dong-Ming and Arapostathis, Ari},
  title   = {On the existence of stationary optimal policies for partially observed {MDPs} under the long-run average cost criterion},
  journal = {Syst. Control Lett.},
  volume  = {55},
  number  = {2},
  pages   = {165--173},
  year    = {2006},
  doi     = {10.1016/j.sysconle.2005.06.009}
}

@article{DemirciKaraYuksel2024AverageCost,
  author  = {Demirci, Yunus Emre and Kara, Ali Devran and Y{\"u}ksel, Serdar},
  title   = {Average cost optimality of partially observed {MDPs}: Contraction of nonlinear filters and existence of optimal solutions and approximations},
  journal = {SIAM J. Control Optim.},
  volume  = {62},
  number  = {6},
  pages   = {2859--2883},
  year    = {2024},
  doi     = {10.1137/24M1643736}
}

@article{Birkhoff1957,
  author  = {Birkhoff, Garrett},
  title   = {Extensions of {J}entzsch's theorem},
  journal = {Trans. Amer. Math. Soc.},
  volume  = {85},
  number  = {1},
  pages   = {219--227},
  year    = {1957},
  doi     = {10.2307/1992971}
}

@article{Bushell1973,
  author  = {Bushell, P. J.},
  title   = {{Hilbert}'s metric and positive contraction mappings in a {Banach} space},
  journal = {Arch. Ration. Mech. Anal.},
  volume  = {52},
  number  = {4},
  pages   = {330--338},
  year    = {1973},
  doi     = {10.1007/BF00247467}
}

@article{LeGlandOudjane2004,
  author  = {{Le Gland}, Fran{\c{c}}ois and Oudjane, Nadia},
  title   = {Stability and uniform approximation of nonlinear filters using the {Hilbert} metric and application to particle filters},
  journal = {Ann. Appl. Probab.},
  volume  = {14},
  number  = {1},
  pages   = {144--187},
  year    = {2004},
  doi     = {10.1214/aoap/1075828050}
}

\end{document}